\documentclass[12pt,a4paper,reqno,twoside]{amsart}
\usepackage[T1]{fontenc}
\usepackage{lmodern}
\usepackage[english]{babel}
\usepackage{amsmath,amssymb,amsthm}
\usepackage{enumitem}
\usepackage{setspace}
\usepackage[margin=2cm]{geometry}
\usepackage{xcolor}
\usepackage{cite}
\usepackage[colorlinks,linkcolor=red,anchorcolor=blue,citecolor=blue,urlcolor=blue]{hyperref}
\hypersetup{
   pdftitle={Gurak's conjecture and the normality of the last Gauss period},
  pdfsubject={The degree and normality of the last Gauss period},
  pdfkeywords={Gauss periods, Gurak's conjecture, normal bases,
               period polynomials, p-adic valuations},
  bookmarksopen=true,bookmarksopenlevel=1
}
\allowdisplaybreaks[4]
\makeatletter
\renewcommand{\subsection}{%
  \@startsection{subsection}{2}{\z@}%
    {1.5ex plus .5ex minus .2ex}%
    {.5ex plus .2ex}%
    {\normalfont\bfseries}%
}
\makeatother

\newtheoremstyle{boldplain}
  {12pt plus 2pt minus 2pt}
  {10pt plus 2pt minus 2pt}
  {\itshape}
  {}
  {\normalfont\bfseries}
  {.}
  {.75em}
  {}

\newtheoremstyle{boldremark}
  {12pt plus 2pt minus 2pt}
  {10pt plus 2pt minus 2pt}
  {\normalfont}
  {}
  {\normalfont\bfseries}
  {.}
  {.75em}
  {}

\newtheoremstyle{boldindented}
  {12pt plus 2pt minus 2pt}
  {10pt plus 2pt minus 2pt}
  {\normalfont}
  {\parindent}
  {\normalfont\bfseries}
  {.}
  {.75em}
  {}

\providecommand{\F}{\mathbb{F}}
\providecommand{\Q}{\mathbb{Q}}
\providecommand{\Z}{\mathbb{Z}}

\providecommand{\Tr}{\operatorname{Tr}}
\providecommand{\Gal}{\operatorname{Gal}}
\providecommand{\ord}{\operatorname{ord}}
\providecommand{\disc}{\operatorname{disc}}

\providecommand{\Norm}{\operatorname{Norm}}

\theoremstyle{boldplain}
\newtheorem{theorem}{Theorem}[section]

\newtheorem{proposition}[theorem]{Proposition}
\newtheorem{lemma}[theorem]{Lemma}
\newtheorem{corollary}[theorem]{Corollary}
\newtheorem{conjecture}[theorem]{Conjecture}

\newtheorem*{corollary*}{Corollary}

\theoremstyle{boldremark}
\newtheorem*{remark*}{Remark}
\newtheorem{example}[theorem]{Example}

\theoremstyle{boldindented}

\numberwithin{equation}{section}

\addtocounter{footnote}{1}

\renewcommand{\footnoterule}{%
  \kern -3pt
  \hrule width 2.5in height 0.4pt
  \kern 3pt
}

\makeatletter
\AtBeginDocument{%
  \renewenvironment{proof}[1][\proofname]
    {%
      \par
      \pushQED{\qed}%
      \normalfont
      \topsep 8pt plus 2pt minus 2pt
      \trivlist
      \item[\hskip\labelsep
        {\normalfont\bfseries
         #1\@addpunct{.}}]%
      \ignorespaces
    }
    {%
      \popQED
      \endtrivlist
      \@endpefalse
    }%
}
\makeatother

\begin{document}
\raggedbottom
\title[Gurak's conjecture on the last Gauss period]
{\fontsize{11pt}{13pt}\selectfont\spaceskip=0.30em\relax
Gurak's conjecture and the normality of the last Gauss period}
\author[S.Y. Qiang]{Shiyuan Qiang}

\address{Center for Discrete Mathematics, Chongqing University,
Chongqing 401331, China}

\address{College of Mathematics and Statistics, Chongqing University,
Chongqing 401331, China}
 
\email{syqiang23@163.com} 
\date{}

\begin{abstract}
Let $q=p^r$ with $p$ prime, and let $\eta_e$ be the last
Gauss period of order $e\mid q-1$ over $\F_q$.
We prove that if $r$ is a prime power and $p\nmid r$,
then $\eta_e$ has degree $e/\gcd(e,(q-1)/(p-1))$ over
$\Q$ and its conjugates form a normal basis of
$\Q(\eta_e)$ over $\Q$.
We establish Gurak's conjecture for $p>e$ when $r$ is
a prime power. When $e$ is a prime power, both the degree
formula and the normality of $\eta_e$ hold for all $p$
and $r$ satisfying $e\mid p^r-1$.
Finally, we show that the $e$ Gauss periods are pairwise
distinct if and only if $e\mid p-1$, in which case all
pairwise differences have $p$-adic valuation $r/e$. 
\end{abstract}



\maketitle

\section{Introduction}\label{sec:introduction}

Let $q=p^r$, where $p$ is a prime and $r\geq1$ is an integer.
Write $\F_q$ for the field of $q$ elements and $\F_p$ for its
prime field. Fix the primitive $p$-th root of unity $\zeta_p=\exp(2\pi i/p)$
and define the canonical additive character of $\F_q$ by
\[
\psi(x)=\zeta_p^{\Tr(x)},\qquad
\Tr(x)=x+x^p+\cdots+x^{p^{r-1}}.
\]
For a positive divisor $e$ of $q-1$, let $H=(\F_q^\times)^e$
be the subgroup of $e$-th powers in $\F_q^\times$.
The \emph{Gauss period} of order $e$ attached to $cH$ is defined by
\[
\eta(c):=\sum_{x\in H}\psi(cx),\qquad c\in\F_q^\times.
\]
Since multiplication by any $h\in H$ permutes the elements of $H$,
we have $\eta(ch)=\eta(c)$. Thus $\eta(c)$ depends only on the
coset $cH$. Let $g$ be a generator of $\F_q^\times$. Since $H=\langle g^e\rangle$,
the cosets of $H$ in $\F_q^\times$ are
$gH,g^2H,\ldots,g^eH$. The period corresponding to the last coset
$g^eH=H$ is called the \emph{last Gauss period} and is given by
\begin{equation}\label{eq:last-period}
\eta_e:=\eta(1)=\sum_{x\in H}\psi(x),
\end{equation}
which is independent of the choice of $g$. We ask when the degree of $\eta_e$ over $\Q$ attains its
natural upper bound and when its conjugates form a normal
basis of $\Q(\eta_e)$ over $\Q$.

\subsection{The degree bound}\label{subsec:intro-degree-bound}
\noindent
All Gauss periods of order $e$ lie in the cyclotomic field
$\Q(\zeta_p)$. We identify $\F_p^\times$ with
$\Gal(\Q(\zeta_p)/\Q)$ via the correspondence
$a\mapsto\sigma_a$, where $\sigma_a$ is determined by
$\sigma_a(\zeta_p)=\zeta_p^a$. For $a\in\F_p^\times$ and
$c\in\F_q^\times$, the $\F_p$-linearity of the trace gives
\begin{equation}\label{eq:intro-galois-action}
\sigma_a\bigl(\eta(c)\bigr)
=\sum_{x\in H}\zeta_p^{a\Tr(cx)}
=\sum_{x\in H}\zeta_p^{\Tr(acx)}
=\eta(ac).
\end{equation}
Put
\[
K=H\cap\F_p^\times,\qquad L=\Q(\zeta_p)^K.
\]
Since $acH=cH$ for all $a\in K$ and $c\in\F_q^\times$,
it follows from \eqref{eq:intro-galois-action} that $K$ fixes
every period. Thus $L$ is a cyclic extension of $\Q$ containing all the periods,
with Galois group $\F_p^\times/K$.

To compute the degree of $L$, put
\begin{equation}\label{eq:intro-delta-d}
M=\frac{q-1}{p-1},\qquad
\delta=\gcd(e,M),\qquad
d=\frac{e}{\delta}.
\end{equation}
Consider the homomorphism
\[
\F_p^\times\longrightarrow\F_q^\times/H,\qquad
a\longmapsto aH,
\]
whose kernel is $K$. Since $g^M$ has order $p-1$, it generates
$\F_p^\times$. The image of the homomorphism is therefore
$\langle(gH)^M\rangle$. As $gH$ has order $e$, the order of
$(gH)^M$ is the least positive integer $j$ such that $e\mid jM$.
It then follows from $\gcd(d,M/\delta)=1$ that this condition is equivalent
to $d\mid j$. Hence the image has order $d$.
In particular, $d\mid p-1$ and for every $c\in\F_q^\times$,
\begin{equation}\label{eq:intro-degree-bound}
[\Q(\eta(c)):\Q]\leq [L:\Q]=[\F_p^\times:K]=d.
\end{equation}

We call the orbit of $cH$ under multiplication by $\F_p^\times$
its \emph{scalar orbit}.
For $a,b\in\F_p^\times$, we have $acH=bcH$ if and only if
$aK=bK$.  Thus each scalar orbit
consists of $d$ cosets. However, distinct cosets in this orbit may
give rise to the same period. By \eqref{eq:intro-galois-action}, their distinct
values form the Galois orbit of $\eta(c)$ over $\Q$.
Hence equality holds in \eqref{eq:intro-degree-bound} if and
only if the $d$ periods on the scalar orbit of $cH$ are
pairwise distinct.

\subsection{The last factor and Gurak's conjecture}
\label{subsec:gurak-conjecture}
\noindent
The $e$ cosets of $H$ in $\F_q^\times$ split into $\delta=e/d$
scalar orbits. Each orbit contributes a factor of degree $d$
over $\Q$ to the period polynomial
\[
\Phi(T)=\prod_{cH\in\F_q^\times/H}\bigl(T-\eta(c)\bigr).
\]
Indeed, by \eqref{eq:intro-galois-action}, the Galois group
permutes the linear factors indexed by the cosets in each orbit.
The image of $\F_p^\times$ in the cyclic group $\F_q^\times/H$
is the unique subgroup of order $d$, namely
$\langle g^\delta H\rangle$. Thus the scalar orbit of $g^wH$
consists of the cosets $g^iH$ with $i\equiv w\pmod{\delta}$.
In our notation, Myerson's factorization
\cite[Theorem~4]{[M-AA81]} takes the form
\[
\Phi(T)=\prod_{w=1}^{\delta}\Phi^{(w)}(T),\qquad
\Phi^{(w)}(T)=\prod_{j=0}^{d-1}
\bigl(T-\eta(g^{w+j\delta})\bigr).
\]
Since $g^{d\delta}H=g^eH=H$, the factor $\Phi^{(\delta)}(T)$
corresponds to the scalar orbit of $H$ and has $\eta_e$ as a root.
Following Gurak \cite{[G-AA95]}, we call it the
\emph{last factor}.

For $c\in\F_q^\times$, write
\[
\operatorname{Stab}(\eta(c))
=\{a\in\F_p^\times:\sigma_a(\eta(c))=\eta(c)\}.
\]
This subgroup contains $K$. Let $m_e(T)$ denote the minimal
polynomial of $\eta_e$ over $\Q$. As $aK$ runs through
$\F_p^\times/K$, the values $\eta(a)=\sigma_a(\eta_e)$
run through the conjugates of $\eta_e$ over $\Q$, possibly
with repetitions. For fixed $b\in\F_p^\times$, applying
$\sigma_{b^{-1}}$ shows that $\eta(a)=\eta(b)$ if and only if
$a\in b\operatorname{Stab}(\eta_e)$. This coset is the union
of $[\operatorname{Stab}(\eta_e):K]$ distinct cosets of $K$.
Thus each conjugate occurs with this multiplicity, and we obtain
\begin{equation}\label{eq:intro-last-factor}
\Phi^{(\delta)}(T)
=\prod_{aK\in\F_p^\times/K}\bigl(T-\eta(a)\bigr)
=m_e(T)^{[\operatorname{Stab}(\eta_e):K]}.
\end{equation}
In particular, the last factor is irreducible over $\Q$ if and
only if $[\Q(\eta_e):\Q]=d$, or equivalently, $\Q(\eta_e)=L$.

Gurak's result \cite[Corollary~1]{[G-CM94]} implies that
at least one Gauss period of order $e$ has degree $d$
over $\Q$. Equivalently, at least one of the factors $\Phi^{(w)}(T)$,
$1\leq w\leq\delta$, is irreducible over $\Q$.
If $\delta=1$, the last factor is the entire period polynomial,
and hence $[\Q(\eta_e):\Q]=d$. If $d=1$, the degree formula
is immediate from \eqref{eq:intro-degree-bound}.
When $\delta>1$ and $d>1$,
however, Gurak's existence theorem alone does not determine
whether $\eta_e$ attains the degree bound.
Gurak \cite[p.~332]{[G-CM94]} suggested that the last factor
should be irreducible over $\Q$ for $p$ sufficiently
large relative to $e$. In view of \eqref{eq:intro-last-factor},
we state the following uniform form of his conjecture in terms
of the degree of $\eta_e$. Here $e$ is fixed and the bound on
$p$ is independent of $r$.

\begin{conjecture}[Gurak]\label{conj1}
For each positive integer $e$, there exists a constant $C(e)$
such that, for every prime $p>C(e)$ and every positive integer
$r$ satisfying $e\mid p^r-1$,
\[
[\Q(\eta_e):\Q]
=\frac{e}{\gcd\!\left(e,\dfrac{p^r-1}{p-1}\right)}.
\]
\end{conjecture}

\subsection{Main results}\label{subsec:main-results}
\noindent
For $r=1$, the degree formula in Conjecture~\ref{conj1}
follows from $\delta=1$. For $r=2$ and $p$ odd, Gurak
announced the irreducibility of the last factor in
\cite[p.~332]{[G-CM94]} and proved it in
\cite[p.~136]{[Gu-CM94]}. More generally, when $r$ is a
prime power coprime to $p$ and $d>1$, he gave a sufficient
condition for irreducibility in terms of fixed points of
Frobenius \cite[Corollary~4]{[Gu-CM94]}.
We show that for the last factor the only Frobenius-fixed
coset in $H/K$ whose representatives have nonzero trace
is $K$ itself.
Thus Gurak's sufficient condition is automatically satisfied
in this case.

\par\medskip
\noindent\textbf{Normality in extensions of prime power degree.}
For every prime power $r$ coprime to $p$, we prove the
degree formula in Conjecture~\ref{conj1} for every $e\mid q-1$,
with no lower bound on $p$ in terms of $e$.
Our main theorem also gives the linear independence of the
$d$ conjugates of $\eta_e$ over $\Q$. Recall that a
\emph{normal basis} of $L$ over $\Q$ is a basis consisting
of the Galois conjugates of a single element of $L$.

\begin{theorem}\label{thm1}
Let $q=p^r$ with $r=\ell^m$, where $p$ and $\ell$ are
distinct primes and $m\geq 1$ is an integer.
For every $e\mid (q-1)$, the family
\begin{equation}\label{eq:normal-family}
\bigl(\eta(a)\bigr)_{aK\in\F_p^\times/K}
\end{equation}
is a normal basis of $L$ over $\Q$. In particular,
\[
\operatorname{Stab}(\eta_e)=K,\qquad
\Q(\eta_e)=L,\qquad [\Q(\eta_e):\Q]=d.
\]
\end{theorem}

\begin{remark*}
Theorem~\ref{thm1} is best possible in the following sense.
For every integer $r\geq2$ that is not a prime power,
there is a set of primes $p\nmid r$ of positive natural
density such that, for each prime in this set, the degree
formula fails for some $e=e(p)$ dividing $p^r-1$.
Here and below, natural density is taken relative to the
primes.

The proof of this general result is substantial and beyond
the scope of this paper. For simplicity, we illustrate
the result in Appendix~\ref{app:degree-six} by giving a proof
for $r=6$, the smallest such degree. Corollary~\ref{cor:multiples} extends the construction to
every positive multiple of $6$.

The normal basis conclusion of Theorem~\ref{thm1} can fail
even when the degree formula holds.
Indeed, for $r=6$ and $p\in\mathcal P$ as in
Theorem~\ref{thm:six}, put $e'=(p^6-1)/171$.
Proposition~\ref{prop:full-degree} shows that
$\Q(\eta_{e'})=\Q(\zeta_p)$, yet the $p-1$ conjugates
of $\eta_{e'}$ satisfy at least four independent linear
relations over $\Q$.

Neither construction contradicts Conjecture~\ref{conj1}.
In the first, $e$ grows with $p$. In the second, the
degree formula holds.
\end{remark*}

For odd $p$, the condition $p\nmid r$ is essential for
Theorem~\ref{thm1} to hold for every $e\mid q-1$.
Indeed, if $p\mid r$, taking $e=q-1$ gives $H=K=\{1\}$.
Then $\eta_e=\zeta_p^r=1$, whereas $d=p-1>1$.

To establish Conjecture~\ref{conj1} for all prime power
extension degrees, it remains to consider the case $r=p^m$.
Write $\varphi$ for Euler's totient function.

\begin{corollary}
Conjecture~\ref{conj1}\label{cor1} holds for all prime power extension
degrees $r$, with $C(e)=e$. More precisely, if $r$ is a prime
power, $e\mid p^r-1$ and $p\nmid\varphi(e)$, then the periods
in \eqref{eq:normal-family} form a normal basis of $L$ over
$\Q$ and $[\Q(\eta_e):\Q]=d$.
\end{corollary}

\par\medskip
\noindent\textbf{A subfield criterion for normality.}
In the proof of Theorem~\ref{thm1}, we use the action of
Frobenius $x\mapsto x^p$ on $H$ to establish the linear
independence of the periods in \eqref{eq:normal-family}
over $\Q$. For $a\in\F_p^\times$, the summand $\psi(ax)$
in $\eta(a)$ is constant on each orbit. Since $r=\ell^m$
with $\ell\ne p$, every nontrivial orbit has length
divisible by $\ell$. The fixed points are precisely the
elements of $K$, and $\Tr(ak)=ark$ for $k\in K$. Hence
\[
\eta(a)\equiv\sum_{k\in K}\zeta_p^{ark}
\pmod{\ell\Z[\zeta_p]}.
\]
Since $p\nmid r$, the cosets $arK$ partition $\F_p^\times$
as $aK$ runs through $\F_p^\times/K$. The sums on the right
therefore have disjoint supports in the integral basis
$(\zeta_p^t)_{t\in\F_p^\times}$ of $\Q(\zeta_p)$. Their
reductions are linearly independent over $\F_\ell$, and
hence the periods in \eqref{eq:normal-family} are linearly
independent over $\Q$.

More generally, when $r=s\ell^m$ with $\ell\ne p$, we consider
the relative Frobenius $x\mapsto x^{p^s}$. Its fixed points
in $H$ form the subgroup $H\cap\F_{p^s}^\times$. The same
orbit argument and the transitivity of the trace show that
$\eta(a)$ is congruent modulo $\ell\Z[\zeta_p]$ to the Gauss
period over $\F_{p^s}$ attached to the coset represented by
$\ell^m a$. The following divisibility condition ensures that
every coset of this subgroup in $\F_{p^s}^\times$ has a
representative in $\F_p^\times$. Thus the problem reduces
to the case of a single scalar orbit.

\begin{theorem}\label{thm:subfield}
Let $q=p^r$ with $r=s\ell^m$, where $p$ and $\ell$ are
distinct primes and $s,m\geq 1$ are integers. If
\begin{equation}\label{eq:divisibility}
\delta\mid\frac{q-1}{p^s-1},
\end{equation}
then the periods in \eqref{eq:normal-family} form a normal
basis of $L$ over $\Q$. In particular, $[\Q(\eta_e):\Q]=d$.
\end{theorem}

Taking $s=1$ in Theorem~\ref{thm:subfield} recovers
Theorem~\ref{thm1}, since $\delta\mid M$ by definition.
In general, the choice of $s$ depends on the prime divisors
of $\delta$ and $r$. A sufficient condition for
\eqref{eq:divisibility} is that $(p^s-1)/(p-1)$ be coprime
to $\delta$. We use this criterion in both parts of the
following corollary when $\delta>1$. If $\delta=1$, no
reduction to a subfield is needed, since the cosets of $H$
already form a single scalar orbit.

\begin{corollary}\label{cor:applications}
Suppose that $p\nmid\varphi(e)$. Then the periods in
\eqref{eq:normal-family} form a normal basis of $L$ over
$\Q$ in each of the following cases.
\begin{enumerate}[label=(\roman*), font=\normalfont]
\item $\delta$ is either $1$ or a prime power, with $r$
arbitrary.
\item $r=p^a\ell^m$, where $\ell$ is a prime distinct from
$p$ and $a,m\geq 0$ are integers.
\end{enumerate}
In either case, $[\Q(\eta_e):\Q]=d$.
\end{corollary}

The hypothesis $p\nmid\varphi(e)$ in
Corollary~\ref{cor:applications} holds whenever $p>e$.
In fact, $p>\delta$ suffices. This follows from
$\varphi(\delta)\leq\delta$ and the equivalence
\[
p\nmid\varphi(e)\quad\Longleftrightarrow\quad
p\nmid\varphi(\delta).
\]
To see this, recall that $p\nmid e$. For any divisor $n$
of $e$, Euler's product formula
$\varphi(n)=n\prod_{t\mid n}(1-1/t)$, where the product
is over the prime divisors of $n$, shows that
$p\mid\varphi(n)$ if and only if $n$ has a prime divisor
$t\equiv 1\pmod p$. Since $d\mid p-1$, no such prime
divides $d$. The equivalence now follows from $e=\delta d$.

If $e$ is a prime power, Conjecture~\ref{conj1} holds
with $C(e)=0$. Indeed, $\delta$ is either $1$ or a prime
power, so Corollary~\ref{cor:applications}\textup{(i)}
applies whenever $p\nmid\varphi(e)$. If $p\mid\varphi(e)$,
the unique prime divisor of $e$ is congruent to $1$ modulo
$p$. Thus $\gcd(e,p-1)=1$, so $d=1$ and $L=\Q$.
Since $\eta_e\equiv |H|\not\equiv0\pmod{1-\zeta_p}$,
the singleton $\{\eta_e\}$ is again a normal basis of
$L$ over $\Q$.

\par\medskip
\noindent\textbf{Distinctness of Gauss periods and normal bases.}
Gauss periods are related to monomial exponential sums
through the identity
\[
S(c):=\sum_{x\in\F_q}\psi(cx^e)=1+e\eta(c),
\qquad c\in\F_q^\times.
\]
Since $\Q(S(1))=\Q(\eta_e)$, Wan's degree formula
\cite[Theorem~4.8]{[W-SSC21]} gives $[\Q(\eta_e):\Q]=d$
when $e\mid p-1$ or $e\mid M$. Indeed, in the first case
$M\equiv r\pmod e$, and in the second $d=1$.
For certain exponents $e\nmid p-1$, Yang and Deng
\cite[Theorems~1.3 and~1.4]{[YD-RJ25]} computed the
$p$-adic valuation of $S(1)$ and determined its degree
under an additional hypothesis.

By \eqref{eq:intro-galois-action}, the degree of $\eta_e$
over $\Q$ is the number of distinct periods on the scalar
orbit of $H$. We now ask when the periods attached to all
$e$ cosets of $H$ are pairwise distinct.
Frobenius invariance gives $\eta(g^p)=\eta(g)$, so
pairwise distinctness forces $g^pH=gH$. As $gH$ has
order $e$, we must have $e\mid p-1$.
For $e>1$ dividing $p-1$, Gurak's factorization theorem
\cite[Proposition~4, Theorem~2 and p.~331]{[G-CM94]}
implies pairwise distinctness if $\delta$ is odd or
$p\equiv1\pmod4$.

We show that $e\mid p-1$ is sufficient in general.
Our proof adapts Wan's argument for $S(1)$
\cite[proof of Theorem~6.5]{[W-SSC21]}
to the difference $S(c)-S(c')$. Fix an embedding of
$\Q(\zeta_p)$ into $\overline{\Q}_p$ and normalize $v_p$
by $v_p(p)=1$. Multiplicative character orthogonality
expresses this difference as a linear combination of
Gauss sums with $p$-adically integral coefficients.
When $e\mid p-1$, these Gauss sums have distinct
valuations by Stickelberger's theorem.
For $cH\ne c'H$, the Gauss sum of least valuation has
a $p$-adic unit coefficient and hence determines
$v_p\bigl(\eta(c)-\eta(c')\bigr)$, since $p\nmid e$.

\begin{theorem}\label{thm:intro-differences}
For $r\geq1$ and $e\mid p^r-1$, the $e$ Gauss periods
\[
\bigl(\eta(c)\bigr)_{cH\in\F_q^\times/H}
\]
are pairwise distinct if and only if $e\mid p-1$.
In this case, for any two distinct cosets $cH$ and $c'H$,
we have
\begin{equation}\label{eq:intro-valuation-difference}
v_p\bigl(\eta(c)-\eta(c')\bigr)=\frac{r}{e}.
\end{equation}
In particular, the discriminant of the period polynomial
$\Phi(T)$ satisfies $v_p(\disc\Phi)=r(e-1)$.
If $e\nmid p-1$, then $\disc\Phi=0$.
\end{theorem}

Suppose that $e\mid p-1$ and fix $c\in\F_q^\times$.
By \eqref{eq:intro-galois-action} and
Theorem~\ref{thm:intro-differences}, the $d$ periods on
the scalar orbit of $cH$ are the distinct Galois conjugates
of $\eta(c)$ over $\Q$. Thus $[\Q(\eta(c)):\Q]=d$.

The Gauss sum valuations used in the proof of
Theorem~\ref{thm:intro-differences} also show that these
conjugates are linearly independent over $\Q$. Indeed,
each associated Lagrange resolvent is a linear combination
of Gauss sums with $p$-adic unit coefficients. The terms
in each expansion have distinct $p$-adic valuations, so
every resolvent is nonzero. Character orthogonality then
gives the following result.

\enlargethispage{\baselineskip}
\begin{corollary}\label{cor:intro-all-orbits}
If $e\mid p-1$, then for every $c\in\F_q^\times$, the
$d$ Gauss periods
\[
\bigl(\eta(ac)\bigr)_{aK\in\F_p^\times/K}
\]
form a normal basis of $L$ over $\Q$.
\end{corollary}

\par\medskip
This paper is organized as follows.
We prove Theorem~\ref{thm1} in Section~\ref{sec:prime-power}
by analyzing Frobenius orbits on $H$.
In Section~\ref{sec:scalar-orbits}, we use an orthogonality
identity to recover Gurak's existence theorem and prove
Corollary~\ref{cor1}. Section~\ref{sec:subfield} treats
the subfield criterion and its applications.
In Section~\ref{sec:valuations}, we compute the $p$-adic
valuations of period differences and Lagrange resolvents.
Appendix~\ref{app:degree-six} gives counterexamples to the
degree formula for every $r$ divisible by $6$. For $r=6$, it also
shows that attaining the degree bound need not imply normality.

\section{Proof of Theorem~\ref{thm1}}\label{sec:prime-power}

In order to prove Theorem~\ref{thm1}, we express the periods in
\eqref{eq:normal-family} in a common basis of
$\mathbb{Q}(\zeta_p)$. For $t\in\mathbb{F}_p$, put
\[
N(t)=\#\{x\in H:\operatorname{Tr}(x)=t\}.
\]
For $a\in\mathbb{F}_p^\times$, we have
$\operatorname{Tr}(ax)=t$ if and only if
$\operatorname{Tr}(x)=a^{-1}t$. Grouping the terms of
$\eta(a)$ according to the value of $\operatorname{Tr}(ax)$,
we obtain
\[
\eta(a)=N(0)+\sum_{t\in\mathbb{F}_p^\times}N(a^{-1}t)\zeta_p^t.
\]
Using $\sum_{t\in\F_p^\times}\zeta_p^t=-1$ to eliminate
the term of trace zero, we have
\begin{equation}\label{eq:trace-expansion}
\eta(a)=\sum_{t\in\mathbb{F}_p^\times}
\bigl(N(a^{-1}t)-N(0)\bigr)\zeta_p^t.
\end{equation}
Multiplying the power basis $1,\zeta_p,\ldots,\zeta_p^{p-2}$
of $A=\Z[\zeta_p]$ by the unit $\zeta_p$ gives the $\Z$-basis
$(\zeta_p^t)_{t\in\F_p^\times}$. Since $\sigma_a(\eta_e)=\eta(a)$,
comparing the coefficients of $\eta(a)$ and $\eta(1)$
in \eqref{eq:trace-expansion} yields
\[
a\in\operatorname{Stab}(\eta_e)
\quad\Longleftrightarrow\quad
N(at)=N(t)\quad\text{for all }t\in\F_p.
\]
The same expansion shows that $\eta_e\ne0$. Otherwise
$N(t)=N(0)$ for all $t\in\F_p$, so $|H|=pN(0)$, which is impossible since $|H|$ divides $q-1$.

\begin{proof}[Proof of Theorem~\ref{thm1}]
Let $r=\ell^m$ with $\ell\ne p$. The Frobenius automorphism
$x\mapsto x^p$ permutes $H$ and preserves the trace.
Thus each set counted by $N(t)$ is a union of Frobenius
orbits. Since the orbit lengths divide $\ell^m$, every
nontrivial orbit has length divisible by $\ell$.

The fixed points of Frobenius in $H$ are precisely the
elements of $K$. For $k\in K$, we have
$\operatorname{Tr}(k)=rk$. Since $p\nmid r$, these traces
run through $rK$ exactly once. Hence
\begin{equation}\label{eq:trace-mod-ell}
N(t)\equiv\#\{k\in K:rk=t\}=
\begin{cases}
1 & \text{if }t\in rK,\\
0 & \text{if }t\notin rK
\end{cases}
\pmod{\ell}.
\end{equation}

If $a\in\operatorname{Stab}(\eta_e)$, then $N(at)=N(t)$
for all $t\in\F_p$. Taking $t=r$ gives $N(ar)=N(r)$.
Since $r\in rK$, \eqref{eq:trace-mod-ell} implies that
$ar\in rK$, whence $a\in K$. The reverse inclusion follows
from \eqref{eq:intro-galois-action}. Thus
$\operatorname{Stab}(\eta_e)=K$, and the Galois correspondence
gives $\Q(\eta_e)=\Q(\zeta_p)^K=L$ and $[\Q(\eta_e):\Q]=d$.

Since $0\notin rK$, we have $N(0)\equiv0\pmod{\ell}$.
For $a\in\F_p^\times$, \eqref{eq:trace-mod-ell} shows that
$N(a^{-1}t)-N(0)$ is congruent modulo $\ell$ to $1$ if
$t\in arK$ and to $0$ otherwise. Thus \eqref{eq:trace-expansion}
gives
\begin{equation}\label{eq:period-mod-ell}
\eta(a)\equiv\sum_{t\in arK}\zeta_p^t
=\sum_{k\in K}\zeta_p^{ark}\pmod{\ell A}.
\end{equation}
As $aK$ runs through $\F_p^\times/K$, the cosets $arK$
partition $\F_p^\times$. The images of $\zeta_p^t$,
$t\in\F_p^\times$, form an $\F_\ell$-basis of $A/\ell A$,
and each basis element occurs in exactly one of the sums
in \eqref{eq:period-mod-ell}.

Suppose that the periods in \eqref{eq:normal-family} satisfy
a nontrivial rational relation. Clearing denominators and
dividing by the greatest common divisor of the resulting
coefficients, we obtain
\[
\sum_{aK\in\F_p^\times/K}n_a\eta(a)=0,\qquad
n_a\in\Z,\qquad \gcd_{aK}n_a=1.
\]
For each class $aK$, the coefficient of $\zeta_p^{ar}$
after reduction modulo $\ell A$ is $n_a\bmod\ell$.
Hence $\ell\mid n_a$ for every $aK$, a contradiction.
The $d$ conjugates of $\eta_e$ are therefore linearly
independent over $\Q$ and form a normal basis of $L$ over $\Q$.
\end{proof}

The comparison of coefficients above relies on the fact
that the images of $\zeta_p^t$, $t\in\F_p^\times$, form
an $\F_\ell$-basis of $A/\ell A$. Reduction modulo a
single prime ideal above $\ell$ need not suffice.
For instance, if $\ell\equiv1\pmod p$, then $\ell$ splits
completely in $\Q(\zeta_p)$ and every prime ideal above
$\ell$ has residue field $\F_\ell$. For $d>1$, the reductions
of the $d$ conjugates of $\eta_e$ modulo any such prime ideal
are therefore linearly dependent over $\F_\ell$.

\begin{remark*}[Gurak's criterion]
For $d>1$, the degree assertion in Theorem~\ref{thm1}
also follows from Gurak's irreducibility criterion
\cite[Corollary~4]{[Gu-CM94]}.
Equation~\eqref{eq:trace-mod-ell} expresses $N(t)$ modulo
$\ell$ as the number of Frobenius-fixed elements of $H$
with trace $t$. Gurak's criterion involves the number of
Frobenius-fixed cosets in $H/K$ whose representatives have
nonzero trace.

In our notation, Gurak's parameters are given by
$E=d$ and $R=M/\delta$. Since $H=\langle g^e\rangle$
and $|K|=(p-1)/d$, the group $H/K$ is cyclic of order
$(q-1)/(e|K|)=R$. For the last factor, $w=\delta$, so
we may take $k=0$ in the congruence $k\equiv w\pmod{\delta}$.
In Gurak's notation this gives $c=1$ and, since
$\gcd(d,R)=1$, $x\equiv0\pmod R$. The permutation in
\cite[(17)--(18)]{[Gu-CM94]} therefore reduces to
$v\mapsto pv$ on $\Z/R\Z$. Under the isomorphism
\[
\Z/R\Z\longrightarrow H/K,\qquad v\longmapsto g^{ev}K,
\]
this permutation corresponds to the Frobenius action
$xK\mapsto x^pK$. Since $\Tr(bx)=b\Tr(x)$ for $b\in K$,
the condition $\Tr(x)\ne0$ depends only on the coset $xK$.
Thus Gurak's parameter $h$ is
\[
h=\#\{xK\in H/K:x^pK=xK,\ \Tr(x)\ne0\}.
\]

We compute $h$ for arbitrary $r$. If $x^pK=xK$, then
$x^p=bx$ for some $b\in K$, so
\[
\Tr(x)=\Tr(x^p)=b\Tr(x).
\]
If $\Tr(x)\ne0$, then $b=1$ and hence
$x\in H\cap\F_p^\times=K$. Thus $K$ is the only possible
coset counted by $h$. Since $K$ is fixed and
$\Tr(1)=r$ in $\F_p$, we obtain
\[
h=
\begin{cases}
1 & \text{if }p\nmid r,\\
0 & \text{if }p\mid r.
\end{cases}
\]

Now let $r=\ell^m$ as in Theorem~\ref{thm1}.
Suppose that $d>1$ and let $u$ be the smallest prime
divisor of $d$. By Gurak's criterion, $\Phi^{(\delta)}(T)$
is irreducible over $\Q$ if $h<\min\{u,\ell\}$.
Gurak \cite[p.~136]{[Gu-CM94]} observed that $h\geq1$
and verified that $h=1$ for $r=2$.
Since $p\nmid r$, the calculation above gives
$h=1<\min\{u,\ell\}$ for all such $r$.
Thus $\Phi^{(\delta)}(T)$ is irreducible, and \eqref{eq:intro-last-factor}
yields $[\Q(\eta_e):\Q]=d$. For $d=1$, this follows
directly from \eqref{eq:intro-degree-bound}.
\end{remark*}

The fixed-point calculation explains the restriction
$\ell\ne p$ in Theorem~\ref{thm1}. If $p\mid r$, every
element of $K$ has trace zero. For odd $p$, the example
$e=q-1$ in Section~\ref{subsec:main-results} then gives
a degree drop. For $p=2$, we always have $d=1$ since
$d\mid p-1$.

\section{Additive orthogonality and Gauss periods on scalar orbits}
\label{sec:scalar-orbits}

In this section, we use the orthogonality of additive
characters to recover the coefficients of a weighted sum
of Gauss periods. The resulting identity yields another
proof of Gurak's existence theorem. When $\delta=1$,
it also gives the linear independence needed for
Corollary~\ref{cor1}.

For each coset $aK\in\F_p^\times/K$, choose a complex
number $n_a$. If $aK=bK$, then $n_a=n_b$ and
$\eta(ac)=\eta(bc)$ for every $c\in\F_q^\times$
since $K\subseteq H$. Put
\[
B(c)=\sum_{aK\in\F_p^\times/K}n_a\eta(ac),
\qquad c\in\F_q^\times,
\]
which is independent of the choice of coset representatives.

For each $b\in\F_p^\times$, we claim that
\begin{equation}\label{eq:orthogonality}
\sum_{c\in\F_q^\times}\bigl(\psi(-bc)-1\bigr)B(c)=qn_b.
\end{equation}
Recall the orthogonality relation
\[
\sum_{c\in\F_q}\psi(cz)=
\begin{cases}
q & \text{if } z=0,\\
0 & \text{if } z\ne0,
\end{cases}
\qquad z\in\F_q.
\]
We expand $B(c)$ on the left-hand side of
\eqref{eq:orthogonality} using
$\eta(ac)=\sum_{y\in aH}\psi(cy)$. Since $\psi(-bc)-1$
vanishes at $c=0$, we may then extend the summation
over $c$ from $\F_q^\times$ to $\F_q$.
Interchanging the order of summation yields
\[
\begin{aligned}
&\sum_{c\in\F_q^\times}\bigl(\psi(-bc)-1\bigr)B(c)\\
&\qquad =
\sum_{aK\in\F_p^\times/K}n_a
\sum_{y\in aH}\left(
\sum_{c\in\F_q}\psi\bigl(c(y-b)\bigr)
-\sum_{c\in\F_q}\psi(cy)\right)\\
&\qquad =
q\sum_{\substack{aK\in\F_p^\times/K\\ b\in aH}}n_a,
\end{aligned}
\]
where the second equality follows from orthogonality
and the fact that $0\notin aH$. Since
$aH\cap\F_p^\times=aK$, we have $b\in aH$ if and only
if $aK=bK$. Thus the sum consists of the single term
$n_b$. Hence the last expression equals $qn_b$,
as claimed.

To prove Gurak's existence theorem, we choose the coefficients
$n_a$ so that $B(c)\ne0$ implies $\operatorname{Stab}(\eta(c))=K$.

\begin{theorem}[Gurak {\cite[Corollary~1]{[G-CM94]}}]
\label{thm:Gurak-existence}
Let $r\geq1$ and $e\mid p^r-1$. Then there exists
$c\in\mathbb{F}_q^\times$ such that
\[
[\mathbb{Q}(\eta(c)):\mathbb{Q}]=d.
\]
\end{theorem}

\begin{proof}
The group $\F_p^\times/K$ is cyclic of order $d$.
Choose a faithful complex character $\lambda$ by sending
a generator to a primitive $d$-th root of unity.
Set $n_a=\lambda(aK)^{-1}$, so that
$n_1=\lambda(K)^{-1}=1$. For $b=1$, the right-hand side
of \eqref{eq:orthogonality} equals $q$. Hence there exists
$c\in\F_q^\times$ such that
\begin{equation}\label{eq:resolvent}
B(c)=\sum_{aK\in\F_p^\times/K}
\lambda(aK)^{-1}\eta(ac)\ne0.
\end{equation}

Suppose that $\sigma_b$ fixes $\eta(c)$ for some
$b\in\F_p^\times$. Applying $\sigma_a$ to the equality
$\eta(bc)=\eta(c)$ gives $\eta(abc)=\eta(ac)$ for every
$a\in\F_p^\times$. Since multiplication by $bK$ permutes
$\F_p^\times/K$, the change of variables $u=ab$ in
\eqref{eq:resolvent} gives
\[
\begin{aligned}
B(c)
&=\sum_{aK}\lambda(aK)^{-1}\eta(abc)=\sum_{uK}\lambda(ub^{-1}K)^{-1}\eta(uc)\\
&=\lambda(bK)\sum_{uK}\lambda(uK)^{-1}\eta(uc)=\lambda(bK)B(c).
\end{aligned}
\]
Since $B(c)\ne0$, we have $\lambda(bK)=1$ and hence
$b\in K$ by the faithfulness of $\lambda$. Conversely,
every element of $K$ fixes $\eta(c)$ by
\eqref{eq:intro-galois-action}. Thus
$\operatorname{Stab}(\eta(c))=K$ and
$[\Q(\eta(c)):\Q]=[\F_p^\times:K]=d$.
\end{proof}

The sum $B(c)$ in \eqref{eq:resolvent} is a Lagrange
resolvent. For $d>1$, the corresponding resolvent of the
modified period $1+e\eta(c)$ is $eB(c)$, since the
nontrivial character $\lambda$ sums to zero.
In this case Gurak \cite[pp.~315--316]{[G-CM94]} used
the nonvanishing of Gauss sums and a Vandermonde determinant
to show that this resolvent is nonzero on at least one
scalar orbit.

Suppose now that $\delta=1$, so that the cosets of $H$
form a single scalar orbit. In this case Myerson
\cite[Theorem~6]{[M-AA81]} proved that the period polynomial
$\Phi(T)$ is irreducible over $\Q$. Applying
\eqref{eq:orthogonality} with arbitrary integer coefficients
$n_a$, we obtain the following strengthening of Myerson's
result. Recall that $A=\Z[\zeta_p]$.

\begin{lemma}\label{lem:single-orbit}
Suppose that $\delta=1$ and let $\ell$ be a prime
distinct from $p$. If
\[
\sum_{aK\in\F_p^\times/K}n_a\eta(a)
\equiv0\pmod{\ell A},\qquad n_a\in\Z,
\]
then $\ell\mid n_a$ for every $aK\in\F_p^\times/K$.
In particular, the periods in \eqref{eq:normal-family}
form a normal basis of $L$ over $\Q$.
\end{lemma}

\begin{proof}
In the definition of $B(c)$, take the coefficients $n_a$
to be the integers in the hypothesis. Thus $B(1)\in\ell A$.
Since $\delta=1$, the image of $\F_p^\times$ in
$\F_q^\times/H$ has order $d=e$ and hence is the whole
quotient. We may therefore write any $c\in\F_q^\times$
as $c=uh$ with $u\in\F_p^\times$ and $h\in H$.
Since $\sigma_u$ fixes each $n_a$,
\eqref{eq:intro-galois-action} gives
\[
B(c)=\sum_{aK} n_a\eta(auh)
    =\sum_{aK} n_a\eta(au)
    =\sigma_u\bigl(B(1)\bigr).
\]
As $\sigma_u$ preserves $\ell A$, we have $B(c)\in\ell A$
for every $c\in\F_q^\times$.

The coefficients $\psi(-bc)-1$ in \eqref{eq:orthogonality}
belong to $A$. Hence
\[
qn_b\in\ell A\cap\Z=\ell\Z
\qquad (b\in\F_p^\times),
\]
where the equality holds because $m/\ell\in A\cap\Q=\Z$
for every $m\in\ell A\cap\Z$. It then follows from $\ell\nmid q$ that $\ell\mid n_b$ for every $bK$.

If the periods in \eqref{eq:normal-family} were linearly
dependent over $\Q$, they would satisfy a nontrivial
linear relation with relatively prime integer coefficients.
The preceding argument shows that all these coefficients
are divisible by $\ell$, a contradiction. Thus the $d$
periods are linearly independent over $\Q$. Since
$[L:\Q]=d$ and $\eta(a)=\sigma_a(\eta_e)$, they form
a normal basis of $L$ over $\Q$.
\end{proof}

The assumption $\ell\ne p$ is used only in passing from
$\ell\mid qn_b$ to $\ell\mid n_b$. In particular, the
lemma applies even when $\ell\mid d$ or $\ell\mid |H|$.

We now combine Theorem~\ref{thm1} with
Lemma~\ref{lem:single-orbit} to prove Corollary~\ref{cor1}.

\begin{proof}[Proof of Corollary~\ref{cor1}]
If $r$ is a positive power of a prime distinct from $p$,
both the degree formula and the normal basis assertion
follow from Theorem~\ref{thm1}. Suppose now that $r=p^m$
with $m\geq0$ and $p\nmid\varphi(e)$.

We claim that $e\mid p-1$ and $\delta=1$. Both assertions
are immediate if $e=1$. For $e>1$, let
$\operatorname{ord}_e(p)$ denote the multiplicative order
of $p$ modulo $e$. Since $e\mid p^r-1$, this order divides
$r$. By Euler's theorem it also divides $\varphi(e)$. Hence
\[
\operatorname{ord}_e(p)\mid\gcd\bigl(p^m,\varphi(e)\bigr)=1.
\]
It follows that $e\mid p-1$. Reducing the geometric sum
modulo $e$, we obtain
\[
M=\frac{q-1}{p-1}=\sum_{i=0}^{r-1}p^i\equiv r\pmod e.
\]
Since $p\nmid e$, this gives
$\delta=\gcd(e,M)=\gcd(e,p^m)=1$, as claimed.

Consequently, all $e$ cosets of $H$ form a single scalar
orbit. By Lemma~\ref{lem:single-orbit}, the periods in
\eqref{eq:normal-family} form a normal basis of $L$ over
$\Q$. In particular, $\eta_e$ has $d$ distinct Galois
conjugates over $\Q$, and hence
$[\Q(\eta_e):\Q]=d=e$.

Finally, since $\varphi(e)\leq e$, the hypothesis
$p\nmid\varphi(e)$ holds whenever $p>e$. Thus $C(e)=e$
suffices uniformly for all prime powers $r$.
\end{proof}

\begin{remark*}
When $\delta=1$, Lemma~\ref{lem:single-orbit} shows that
all $e$ periods have degree $d$ over $\Q$, with no
restriction on $r$. The periods $\eta(c)$ with
$c\in\F_p^\times H$ are precisely the Galois conjugates
of $\eta_e$. Under the hypotheses of Theorem~\ref{thm1},
they all have degree $d$. When $\delta>1$, however,
the periods on other scalar orbits need not attain
this degree.

Let $r\geq1$ be arbitrary and fix $c\in\F_q^\times$ and
$j\geq1$. For $a\in\F_p^\times$, we have
$c^{p^j}H=acH$ if and only if $c^{p^j-1}\in aH$.
Thus the $j$-th power of Frobenius sends $cH$ to a
distinct coset in the same scalar orbit precisely when
\begin{equation}\label{eq:smaller-degree}
c^{p^j-1}\in(\F_p^\times H)\setminus H.
\end{equation}
In this case, write $c^{p^j-1}=ah$ with
$a\in\F_p^\times\setminus K$ and $h\in H$.
Since $x\mapsto x^{p^j}$ permutes $H$ and preserves the
trace, \eqref{eq:intro-galois-action} gives
\[
\sigma_a\bigl(\eta(c)\bigr)
=\eta(ac)=\eta(ach)=\eta(c^{p^j})
=\sum_{x\in H}\psi\bigl((cx)^{p^j}\bigr)=\eta(c).
\]
It then follows from $a\notin K$ that the stabilizer
$\operatorname{Stab}(\eta(c))$ properly contains $K$,
and hence $[\Q(\eta(c)):\Q]<d$. Since Frobenius fixes every coset $aH$ with
$a\in\F_p^\times$, condition \eqref{eq:smaller-degree}
cannot hold on the scalar orbit of $H$.
\end{remark*}

\begin{example}[Gurak {\cite[Example~1]{[Gu-CM94]}}]
\label{ex:three-orbits}
Let $p=7$, $r=3$ and $e=18$. Then $M=57$,
$\delta=\gcd(18,57)=3$ and $d=6$. The three scalar orbits
are represented by $H$, $gH$ and $g^2H$. By
Theorem~\ref{thm1}, the six periods on the orbit of $H$
form a normal basis of $L$ over $\Q$.

For the other two scalar orbits, let $b=g^{57}$, a generator of $\F_7^\times$.
Since $[\F_7^\times:K]=6$, we have $K=\{1\}$. For $i=1,2$,
the congruence $2\cdot57\equiv6\pmod{18}$ gives
\[
(g^i)^{7-1}H=g^{6i}H=b^{2i}H.
\]
In each case $b^{2i}$ has order $3$ and hence lies
outside $K$. Thus \eqref{eq:smaller-degree} holds with
$c=g^i$ and $j=1$. By the preceding remark,
$\operatorname{Stab}(\eta(g^i))$ contains
$\langle b^{2i}\rangle$, and so $[\Q(\eta(g^i)):\Q]\leq 6/3=2$.

Gurak's computation shows that equality holds in both
cases. Indeed, the factors $\Phi^{(1)}(T)$ and
$\Phi^{(2)}(T)$ are, in some order,
\[
(T^2+4T+11)^3,\qquad (T^2-3T+4)^3.
\]
The quadratics have discriminants $-28$ and $-7$,
respectively, so both are irreducible over $\Q$.
Thus the periods on the orbits of $H$, $gH$ and $g^2H$
have degrees $6$, $2$ and $2$, respectively.
\end{example}

\section{A subfield criterion for normality and its applications}
\label{sec:subfield}

We return to the last Gauss period. Under the hypotheses
of Theorem~\ref{thm1}, the fixed points of Frobenius in
$H$ are precisely the elements of $K$, and their traces
are distinct. For the relative Frobenius $x\mapsto x^{p^s}$,
the fixed subgroup may be larger, and its elements need
not have distinct traces. When $r=s\ell^m$ with $\ell\ne p$,
transitivity of the trace shows that restricting the sum
defining each period in \eqref{eq:normal-family} to this
subgroup yields a Gauss period over $\F_{p^s}$.
The divisibility condition \eqref{eq:divisibility} ensures
that these periods have order $d$ and that the corresponding
cosets form a single scalar orbit. Lemma~\ref{lem:single-orbit}
then applies.

Throughout this section, for each positive divisor $s$ of $r$, put
\[
M_s=\frac{p^s-1}{p-1},\qquad D_s=\frac{q-1}{p^s-1}.
\]

\begin{proof}[Proof of Theorem~\ref{thm:subfield}]
Write $F:=\F_{p^s}$ and $J:=H\cap F^\times$.
We first show that every coset of $J$ in $F^\times$
has a representative in $\F_p^\times$. To this end,
we compare the images of $\F_p^\times$ and $F^\times$
in $\F_q^\times/H$.

Let $\pi:\F_q^\times\to\F_q^\times/H$ be the natural
projection. By \eqref{eq:intro-degree-bound},
$|\pi(\F_p^\times)|=[\F_p^\times:K]=d=e/\delta$.
The element $g^{D_s}$ has order $(q-1)/D_s=p^s-1$
and hence generates $F^\times$. Since $gH$ has order $e$,
we obtain
\[
|\pi(F^\times)|
=[F^\times:J]
=\operatorname{ord}\bigl((gH)^{D_s}\bigr)
=\frac{e}{\gcd(e,D_s)}.
\]
The identities $M=M_sD_s$ and $\delta=\gcd(e,M)$ give
$\gcd(e,D_s)=\gcd(\delta,D_s)$.
Comparing the orders of the two images and using
$\pi(\F_p^\times)\subseteq\pi(F^\times)$, we find that
\[
\pi(\F_p^\times)=\pi(F^\times)
\quad\Longleftrightarrow\quad
\gcd(\delta,D_s)=\delta
\quad\Longleftrightarrow\quad
\delta\mid D_s.
\]

By the preceding equivalence and \eqref{eq:divisibility},
for each $y\in F^\times$, there exists $a\in\F_p^\times$
such that $yH=aH$. Then $y/a\in H\cap F^\times=J$,
and so $yJ=aJ$. Thus the homomorphism $\F_p^\times\to F^\times/J$,
$a\mapsto aJ$, is surjective with kernel $\F_p^\times\cap J=K$.
It follows that
\begin{equation}\label{eq:subfield-quotient}
F^\times=\F_p^\times J,\qquad
\F_p^\times/K\xrightarrow{\ \sim\ }F^\times/J,\qquad
aK\longmapsto aJ.
\end{equation}
Since $F^\times$ is cyclic and $[F^\times:J]=d$,
we have $J=(F^\times)^d$. By \eqref{eq:subfield-quotient},
the cosets of $J$ in $F^\times$ form a single scalar orbit.
Thus $\gcd(d,M_s)=1$, and Lemma~\ref{lem:single-orbit}
applies to the periods of order $d$ over $F$.
Since $J\cap\F_p^\times=K$, the indexing group
$\F_p^\times/K$ and the fixed field $L$ remain unchanged.

We next compare the Gauss periods of order $e$ over $\F_q$
with those of order $d$ over $F$. For $y\in F$ and
$u\in F^\times$, put
\[
\psi_s(y)=\zeta_p^{\Tr_{F/\F_p}(y)},\qquad
\eta_J(u)=\sum_{x\in J}\psi_s(ux).
\]
The relative Frobenius $x\mapsto x^{p^s}$ permutes $H$
and fixes precisely the elements of $J$.
For $a\in\F_p^\times$, the summand $\psi(ax)$ is constant
on each orbit, since $a^{p^s}=a$ and the trace is invariant
under Frobenius. Each orbit has length dividing
$[\F_q:F]=\ell^m$. Thus every nontrivial orbit has length
divisible by $\ell$ and contributes an element of $\ell A$
to $\eta(a)$, where $A=\Z[\zeta_p]$.

It remains to express the summands at the fixed points
in terms of $\psi_s$. For $y\in F$, we have
$\Tr_{\F_q/F}(y)=[\F_q:F]y=\ell^m y$.
Transitivity of the trace gives
\[
\Tr_{\F_q/\F_p}(y)
=\Tr_{F/\F_p}\bigl(\Tr_{\F_q/F}(y)\bigr)
=\Tr_{F/\F_p}(\ell^m y).
\]
Applying this identity with $y=ax$ and summing over
$x\in J$, we obtain
\begin{equation}\label{eq:subfield-congruence}
\eta(a)\equiv\sum_{x\in J}\psi(ax)
=\sum_{x\in J}\psi_s(\ell^m ax)
=\eta_J(\ell^m a)\pmod{\ell A}.
\end{equation}
Here the product $\ell^m a$ is taken in $\F_p$ before
the character sum is reduced modulo $\ell A$.
Since $\ell\ne p$, the map $aK\mapsto\ell^m aK$
is a permutation of $\F_p^\times/K$, even when $p\mid s$.

Suppose that the periods in \eqref{eq:normal-family}
are linearly dependent over $\Q$. We may then choose
a nontrivial relation among them with relatively prime
integer coefficients $n_a$. Reducing this relation
modulo $\ell A$ and using \eqref{eq:subfield-congruence},
we obtain
\[
0=\sum_{aK\in\F_p^\times/K} n_a\eta(a)
\equiv\sum_{aK\in\F_p^\times/K} n_a\eta_J(\ell^m a)
\pmod{\ell A}.
\]
Reindexing the second sum by $bK=\ell^m aK$ and applying
the first assertion of Lemma~\ref{lem:single-orbit} over $F$,
we find that $\ell\mid n_a$ for every $aK$, a contradiction.

Consequently, the $d$ periods in \eqref{eq:normal-family} are
linearly independent over $\Q$. Since $[L:\Q]=d$ and
$\eta(a)=\sigma_a(\eta_e)$, they form a normal basis
of $L$ over $\Q$. In particular, $[\Q(\eta_e):\Q]=d$.
\end{proof}

We next consider how to choose the subfield $\F_{p^s}$
in Theorem~\ref{thm:subfield}. We seek a divisor $s$ of
$r$ such that $r/s$ is a positive power of a prime
$\ell\ne p$ and \eqref{eq:divisibility} holds.
To verify the latter condition, recall that $\delta\mid M$
and that $M=M_sD_s$. Thus, if $M_s$ is coprime to
$\delta$, then $D_s$ must be divisible by $\delta$.
We use this observation to prove both parts of
Corollary~\ref{cor:applications}.

\begin{proof}[Proof of Corollary~\ref{cor:applications}]
Since $\varphi(u)\mid\varphi(e)$ for every divisor $u$ of $e$,
the hypothesis $p\nmid\varphi(e)$ implies that
$p\nmid\varphi(u)$ for all $u\mid e$.

\smallskip
\indent\textup{Part (i).} If $\delta=1$, the assertion follows from
Lemma~\ref{lem:single-orbit}.
Assume that $\delta=t^j$ for some prime $t$ and integer $j\geq1$.
Since $\delta=\gcd(e,M)$, we have $t\mid e$ and $t\mid M$.
In particular, $t\ne p$ because $e\mid p^r-1$.
To apply Theorem~\ref{thm:subfield}, it suffices to find
a prime divisor $\ell\ne p$ of $r$ such that $t\nmid M_s$,
where $r=s\ell^m$ with $m\geq1$ and $\ell\nmid s$.

Suppose first that $t\mid p-1$. Since $p\equiv1\pmod t$,
we have
\[
M=\sum_{i=0}^{r-1}p^i\equiv r\pmod t,\qquad
M_s=\sum_{i=0}^{s-1}p^i\equiv s\pmod t.
\]
Since $t\mid M$, the first congruence gives $t\mid r$.
Taking $\ell=t$, we have $t\nmid s$ and hence
$t\nmid M_s$ by the second congruence.

Suppose next that $t\nmid p-1$. Then $\ord_t(p)>1$.
Since $t\mid p^r-1$, we have $\ord_t(p)\mid r$.
By Fermat's little theorem, $\ord_t(p)$ also divides
$t-1=\varphi(t)$. As $t\mid e$, we have $p\nmid\varphi(t)$
and hence $p\nmid\ord_t(p)$. Choose any prime divisor
$\ell$ of $\ord_t(p)$. Then $\ell\mid r$ and $\ell\ne p$.
It then follows from $\ell\nmid s$ that $\ord_t(p)\nmid s$.
Hence $p^s\not\equiv1\pmod t$, and so $t\nmid M_s$.

In either case, $\gcd(\delta,M_s)=1$. Since $\delta\mid M_sD_s$,
we obtain $\delta\mid D_s$. Part~(i) follows from
Theorem~\ref{thm:subfield}.

\smallskip
\indent\textup{Part (ii).}
Write $r=p^a\ell^m$ and take $s=p^a$.
Although $e$ divides $p^r-1$, it need not divide $p^s-1$.
We therefore put $e_s=\gcd(e,p^s-1)$.

Since $e_s\mid e$, we have $p\nmid\varphi(e_s)$.
The argument in the proof of Corollary~\ref{cor1},
with $(r,e)$ replaced by $(s,e_s)$,  yields
$e_s\mid p-1$ and $\gcd(e_s,M_s)=1$. As $M_s\mid p^s-1$, it follows that
\[
\gcd(e,M_s)=\gcd(e,p^s-1,M_s)=\gcd(e_s,M_s)=1.
\]
Since $\delta\mid e$, we also have $\gcd(\delta,M_s)=1$.
Together with $\delta\mid M_sD_s$, this gives
$\delta\mid D_s$.

If $m\geq1$, the assertion follows from
Theorem~\ref{thm:subfield}.
If $m=0$, then $s=r$ and $D_s=1$, whence $\delta=1$.
In this case, Lemma~\ref{lem:single-orbit} applies.
\end{proof}

The hypothesis $p\nmid\varphi(e)$ cannot be omitted from
either part of Corollary~\ref{cor:applications}. For instance,
take $p=r=3$ and $e=q-1=26$.
Here $\varphi(26)=12$ is divisible by $3$, while
$\delta=\gcd(26,13)=13$ is prime.
Moreover, $r=p$ corresponds to $a=1$ and $m=0$ in part~\textup{(ii)}.
Since $H=\{1\}$, we have $\eta_e=\zeta_3^3=1$.
Thus $[\Q(\eta_e):\Q]=1$, whereas $d=e/\delta=2$.

The next two examples illustrate the choice of $\F_{p^s}$
in the proof of \mbox{Corollary~\ref{cor:applications}}.

\begin{example}\label{ex:order}
Let $p=19$, $r=10$ and $e=15$. Since $19\equiv1\pmod3$
and $19\equiv-1\pmod5$, we have $15\mid19^{10}-1$ and
\[
M=\sum_{i=0}^{9}19^i\equiv1\pmod3,\qquad M\equiv0\pmod5.
\]
Hence $\delta=\gcd(15,M)=5$ and $d=3$.
Since $\varphi(15)=8$ is prime to $19$,
part~\textup{(i)} of Corollary~\ref{cor:applications} applies.

Here $t=5$ does not divide $p-1$.
Since $\ord_5(19)=2$, we take $\ell=2$ and $s=10/2=5$.
Then
\[
D_5=\frac{19^{10}-1}{19^5-1}
=19^5+1\equiv0\pmod5.
\]
Thus \eqref{eq:divisibility} holds for the subfield $\F_{19^5}$.
By Theorem~\ref{thm:subfield}, the three conjugates of
$\eta_{15}$ form a normal basis of the unique cubic subfield
of $\Q(\zeta_{19})$ over $\Q$.
\end{example}

\begin{example}\label{ex:small-p}
Let $p=3$, $r=15$ and $e=22$.
Since $3^5-1=22\cdot11$ and $5\mid15$, we have
$22\mid3^{15}-1$. Moreover,
\[
M=\frac{3^{15}-1}{3-1}=121(1+3^5+3^{10})
\]
is odd and divisible by $11$.
Hence $\delta=\gcd(22,M)=11$ and $d=2$.
Although $p<\delta$, the hypothesis $p\nmid\varphi(e)$
is satisfied, since $\varphi(22)=10$.

Both parts of the proof of Corollary~\ref{cor:applications}
lead to the same subfield $\F_{3^3}$.
In part~\textup{(i)}, we have $t=11$ and $\ord_{11}(3)=5$,
so we take $\ell=5$ and $s=15/5=3$.
In part~\textup{(ii)}, the factorization $r=3\cdot5$
gives $a=m=1$ and $s=p^a=3$, with
\[
e_s=\gcd(22,3^3-1)=2,\qquad M_s=13.
\]
Here $p\mid s$, but the scalar $\ell^m=r/s=5$ in
\eqref{eq:subfield-congruence} is nonzero in $\F_3$.
It follows from either part of the corollary that
the two conjugates of $\eta_{22}$ form a normal basis
of $L=\Q(\zeta_3)$ over $\Q$.
\end{example}

In the preceding two examples, $\delta$ is prime.
The following example shows that Theorem~\ref{thm:subfield}
can yield a normal basis even when neither part of
Corollary~\ref{cor:applications} applies.

\begin{example}\label{ex:six}
Let $p=5$, $r=6$ and $e=12$. Then $M=3906$,
$\delta=\gcd(12,3906)=6$ and $d=2$.
Here $\delta$ is not a prime power, and $r$ is not of the
form $5^a\ell^m$ for any prime $\ell$.
Nevertheless, applying the argument in the proof of
part~\textup{(i)} of Corollary~\ref{cor:applications}
to $t=2$ and $t=3$ gives $\ell=2$ in both cases,
since $2\mid5-1$ and $\ord_3(5)=2$.
Taking $s=3$, we obtain
\[
M_3=31,\qquad D_3=5^3+1=126\equiv0\pmod6.
\]
Thus \eqref{eq:divisibility} holds.

Since $[\F_5^\times:K]=2$, we have $K=\{\pm1\}$ and
$L=\Q(\zeta_5+\zeta_5^{-1})=\Q(\sqrt{5})$.
Taking $1$ and $2$ as representatives of the two cosets
of $K$ in $\F_5^\times$, we deduce from
Theorem~\ref{thm:subfield} that $\{\eta(1),\eta(2)\}$
is a normal basis of $L$ over $\Q$.

We now compute these two periods explicitly.
Since $|H|=(5^6-1)/12=1302$, the elements of $H$ are
precisely the $1302$ distinct roots of $X^{1302}-1$.
Hence the trace counts defined in Section~\ref{sec:prime-power}
are given by
\[
N(t)=\deg\gcd\left(X^{1302}-1,\,
\sum_{i=0}^{5}X^{5^i}-t\right)
\qquad (t\in\F_5),
\]
where the gcd is taken in $\F_5[X]$.
As $-1\in H$, we have $N(-t)=N(t)$.
It therefore suffices to compute $N(0)$, $N(1)$, and $N(2)$.
Using the congruence
\[
X^{3125}\equiv X^{521}\pmod{X^{1302}-1}
\]
and the Euclidean algorithm, we obtain
\[
\bigl(N(0),N(1),N(2),N(3),N(4)\bigr)
=(252,250,275,275,250).
\]

Put $u=\zeta_5+\zeta_5^{-1}=(\sqrt{5}-1)/2$.
Then $\zeta_5^2+\zeta_5^{-2}=-1-u$.
Grouping the terms corresponding to $t$ and $-t$, we obtain
\[
\begin{aligned}
\eta(1)&=252+250u+275(-1-u)
       =\frac{-21-25\sqrt{5}}{2},\\
\eta(2)&=252+250(-1-u)+275u
       =\frac{-21+25\sqrt{5}}{2}.
\end{aligned}
\]
Their sum and difference are $-21$ and $-25\sqrt{5}$,
respectively, so the two periods span $L$ over $\Q$.
\end{example}

\section{Differences of Gauss periods and normal bases}
\label{sec:valuations}

When $e\mid p-1$, the Gauss sums occurring in the expansion
of $e\eta(c)$ have pairwise distinct $p$-adic valuations.
We use this fact to establish the valuation formula for
differences of Gauss periods in Theorem~\ref{thm:intro-differences}.
The same valuations also yield the nonvanishing of the
Lagrange resolvents associated with each scalar orbit,
from which Corollary~\ref{cor:intro-all-orbits} follows.

\subsection{Valuations of Gauss sums and period differences}
\label{subsec:differences}

For $c\in\F_q^\times$, the monomial exponential sum $S(c)$
satisfies
\begin{equation}\label{eq:monomial}
S(c)=\sum_{x\in\F_q}\psi(cx^e)=1+e\eta(c).
\end{equation}
Indeed, the term at $x=0$ is $1$, and the map
$x\mapsto x^e$ from $\F_q^\times$ onto $H$ is $e$-to-one.

Recall that we have fixed an embedding of the cyclotomic
field $\Q(\zeta_p)$ generated by the values of $\psi$
into $\overline{\Q}_p$ and normalized the $p$-adic
valuation by $v_p(p)=1$. We identify $\F_q$ with the subfield of order $q$ in
the residue field of $\overline{\Q}_p$.
Let $\omega\colon\F_q^\times\to\overline{\Q}_p^\times$
be the Teichm\"uller character. Thus, for each $y\in\F_q^\times$, $\omega(y)$ is the unique
$(q-1)$st root of unity whose reduction is $y$.

Put $\chi=\omega^{-(q-1)/e}$.
Since $\omega$ has order $q-1$, the character $\chi$ has
order $e$ and kernel $H=(\F_q^\times)^e$.
For $0\leq i<e$, let
\[
G_i=\sum_{y\in\F_q^\times}\chi^i(y)\psi(y)
\]
be the $p$-adic Gauss sum associated with $\chi^i$ and $\psi$.
With the same choice of $\zeta_p$, our $G_i$ is the
negative of Wan's $G_r\bigl(i(q-1)/e\bigr)$
\cite[\S~6.1]{[W-SSC21]}, since $\chi^i=\omega^{-i(q-1)/e}$.
The sign does not affect the $p$-adic valuation.
The powers $\chi^0,\ldots,\chi^{e-1}$ induce all the
characters of $\F_q^\times/H$.
By character orthogonality,
\[
\sum_{i=0}^{e-1}\chi^i(y)=
\begin{cases}
e & \text{if } y\in H,\\
0 & \text{otherwise}
\end{cases}
\qquad (y\in\F_q^\times).
\]
For $c\in\F_q^\times$, multiplying both sides by $\psi(cy)$
and summing over $y\in\F_q^\times$ yields
\begin{equation}\label{eq:gauss-expansion}
e\eta(c)
=\sum_{i=0}^{e-1}\sum_{y\in\F_q^\times}
  \chi^i(y)\psi(cy)
=\sum_{i=0}^{e-1}\chi(c)^{-i}G_i,
\end{equation}
where the last equality follows by setting $z=cy$ and
using $\chi^i(y)=\chi(c)^{-i}\chi^i(z)$.
Since $\psi$ is nontrivial, additive orthogonality gives
$G_0=\sum_{y\in\F_q^\times}\psi(y)=-1$.
Combining \eqref{eq:monomial} and \eqref{eq:gauss-expansion},
we therefore obtain
\[
S(c)=\sum_{i=1}^{e-1}\chi(c)^{-i}G_i.
\]

To determine the $p$-adic valuation of $S(c)-S(c')$
for distinct cosets $cH$ and $c'H$, we use the following
special case of Stickelberger's theorem. Here $r$ and $e$
correspond to Wan's $k$ and $d$, respectively.

\begin{lemma}[Wan {\cite[Example~6.4]{[W-SSC21]}}]
\label{lem:gauss-valuation}
Suppose that $e\mid p-1$. Then
\[
v_p(G_i)=\frac{ri}{e}\qquad (1\leq i\leq e-1).
\]
\end{lemma}

Since $G_0=-1$, the valuation formula in
Lemma~\ref{lem:gauss-valuation} also holds for $i=0$.

\begin{proof}[Proof of Theorem~\ref{thm:intro-differences}]
Since the Frobenius automorphism permutes $H$ and preserves
the trace, we have
\[
\eta(g^p)=\sum_{x\in H}\psi\bigl((gx)^p\bigr)
=\sum_{x\in H}\psi(gx)=\eta(g).
\]
If the $e$ Gauss periods are pairwise distinct, then
$g^pH=gH$, so $(gH)^{p-1}=H$. As $gH$ has order $e$
in $\F_q^\times/H$, it follows that $e\mid p-1$.
If $e\nmid p-1$, the distinct cosets $gH$ and $g^pH$
give rise to the same Gauss period, and hence $\disc\Phi=0$.

Conversely, suppose that $e\mid p-1$. For $e=1$, the
assertions are immediate since \mbox{$\Phi(T)=T+1$}~has
discriminant $1$. Assume henceforth that $e>1$, and let
$c,c'\in\F_q^\times$ with $cH\ne c'H$.
Subtracting the Gauss sum expansions of $S(c)$ and $S(c')$
gives
\[
S(c)-S(c')
=\sum_{i=1}^{e-1}
\bigl(\chi(c)^{-i}-\chi(c')^{-i}\bigr)G_i.
\]
All coefficients are $p$-adically integral, being
differences of roots of unity. By the definition of
the Teichm\"uller character, the coefficient of $G_1$
reduces to $c^{(q-1)/e}-(c')^{(q-1)/e}$.
This is nonzero because $cH\ne c'H$ and the map
$y\mapsto y^{(q-1)/e}$ on $\F_q^\times$ has kernel $H$.
Thus the coefficient of $G_1$ is a $p$-adic unit.

By Lemma~\ref{lem:gauss-valuation}, the term with $i=1$
has valuation $r/e$, and every other nonzero term has
valuation at least $2r/e$. The minimum is therefore unique.
Using the non-Archimedean property, \eqref{eq:monomial}
and $p\nmid e$, we obtain
\[
v_p\bigl(\eta(c)-\eta(c')\bigr)
=v_p\bigl(S(c)-S(c')\bigr)=\frac{r}{e}.
\]
This proves \eqref{eq:intro-valuation-difference} and
shows that the $e$ Gauss periods are pairwise distinct.

Finally, let $\alpha_1,\ldots,\alpha_e$ denote the roots
of $\Phi(T)$. By \eqref{eq:intro-valuation-difference},
we have $v_p(\alpha_i-\alpha_j)=r/e$ for all $i\ne j$.
Since
\[
\disc\Phi=\prod_{1\leq i<j\leq e}(\alpha_i-\alpha_j)^2,
\]
it follows that
\[
v_p(\disc\Phi)
=2\sum_{1\leq i<j\leq e}v_p(\alpha_i-\alpha_j)
=2\binom{e}{2}\frac{r}{e}
=r(e-1).\qedhere
\]
\end{proof}

\subsection{Lagrange resolvents and normal bases on scalar orbits}
\label{subsec:all-orbits}

When $e\mid p-1$, \eqref{eq:intro-galois-action} and
Theorem~\ref{thm:intro-differences} show that the $d$
periods on each scalar orbit are distinct Galois conjugates
in $L$. Since $[L:\Q]=d$, it remains to prove their linear
independence over $\Q$. We use
Lemma~\ref{lem:gauss-valuation} to show that each
associated Lagrange resolvent is nonzero.

\begin{proof}[Proof of Corollary~\ref{cor:intro-all-orbits}]
Assume that $e\mid p-1$ and fix $c\in\F_q^\times$.
Since $\ker\chi=H$, the restriction of $\chi$ to
$\F_p^\times$ has kernel $H\cap\F_p^\times=K$ and hence
induces a faithful character of $\F_p^\times/K$.
As this quotient is cyclic of order $d$, its characters
are precisely the maps $aK\mapsto\chi(a)^j$ with $0\leq j<d$.

For each such $j$, consider the Lagrange resolvent
\[
R_j(c)=\sum_{aK\in\F_p^\times/K}\chi(a)^j\eta(ac).
\]
Using \eqref{eq:gauss-expansion} to expand $\eta(ac)$
and interchanging the order of summation, we obtain
\[
\begin{aligned}
R_j(c)
&=\frac{1}{e}\sum_{aK}\chi(a)^j
  \sum_{i=0}^{e-1}\chi(ac)^{-i}G_i\\
&=\frac{1}{e}\sum_{i=0}^{e-1}\chi(c)^{-i}G_i
  \sum_{aK}\chi(a)^{j-i}.
\end{aligned}
\]
By character orthogonality on $\F_p^\times/K$,
\[
\sum_{aK}\chi(a)^{j-i}=
\begin{cases}
d & \text{if } i\equiv j\pmod d,\\
0 & \text{otherwise}.
\end{cases}
\]
Since $e=d\delta$, the indices $0\leq i<e$ satisfying
$i\equiv j\pmod d$ are precisely $i=j+kd$ with
$0\leq k<\delta$. Hence
\begin{equation}\label{eq:resolvent-expansion}
R_j(c)=\frac{d}{e}\sum_{k=0}^{\delta-1}
\chi(c)^{-(j+kd)}G_{j+kd}.
\end{equation}
Since $d/e=1/\delta$, $\delta\mid p-1$, and $\chi(c)$
is a root of unity, all the coefficients in
\eqref{eq:resolvent-expansion} are $p$-adic units.
By Lemma~\ref{lem:gauss-valuation}, the term indexed by $k$
has valuation
\[
v_p(G_{j+kd})=\frac{r(j+kd)}{e}
=\frac{rj}{e}+k\frac{r}{\delta}.
\]
This also holds for $j=k=0$, since $G_0=-1$.
The minimum is attained only at $k=0$. Hence
\begin{equation}\label{eq:resolvent-valuation}
v_p\bigl(R_j(c)\bigr)=\frac{rj}{e}
\qquad (0\leq j<d).
\end{equation}

To prove linear independence, suppose that
\[
\sum_{aK}n_a\eta(ac)=0,\qquad n_a\in\Q.
\]
Applying $\sigma_b$ and using \eqref{eq:intro-galois-action},
we obtain $\sum_{aK}n_a\eta(abc)=0$ for each
$bK\in\F_p^\times/K$.
We regard these relations as identities in
$\overline{\Q}_p$ via the fixed embedding.
For $0\leq j<d$, we multiply the relation corresponding
to $bK$ by $\chi(b)^j$ and sum over $bK$.
Setting $u=ab$ in the inner sum and using
$\chi(b)^j=\chi(a)^{-j}\chi(u)^j$, we obtain
\[
\begin{aligned}
0&=\sum_{aK}n_a\sum_{bK}\chi(b)^j\eta(abc)\\
 &=\sum_{aK}n_a\chi(a)^{-j}
   \sum_{uK}\chi(u)^j\eta(uc)\\
 &=R_j(c)\sum_{aK}n_a\chi(a)^{-j}.
\end{aligned}
\]
Since $R_j(c)\ne0$ by \eqref{eq:resolvent-valuation},
it follows that
\[
\sum_{aK}n_a\chi(a)^{-j}=0
\qquad (0\leq j<d).
\]

For each $bK\in\F_p^\times/K$, we have
\[
0=\sum_{j=0}^{d-1}\chi(b)^j\sum_{aK}n_a\chi(a)^{-j}
=\sum_{aK}n_a\sum_{j=0}^{d-1}\chi(ba^{-1})^j.
\]
By character orthogonality, the inner sum equals $d$
if $aK=bK$ and vanishes otherwise. Hence $d\,n_b=0$
for every $bK$, so all the coefficients vanish. Thus the
$d$ periods $\eta(ac)$, indexed by
$aK\in\F_p^\times/K$, are linearly independent over $\Q$.
Recall from \eqref{eq:intro-galois-action} and
Theorem~\ref{thm:intro-differences} that these $d$ periods
are precisely the Galois conjugates of $\eta(c)$ over $\Q$.
Since they lie in $L$ and $[L:\Q]=d$, they form a normal
basis of $L$ over $\Q$.
\end{proof}

The following example illustrates the valuation formula
in Theorem~\ref{thm:intro-differences} and the normal basis
assertion of Corollary~\ref{cor:intro-all-orbits} in the
quadratic case.

\begin{example}\label{ex:quadratic}
Let $p=5$, $r=2$ and $e=4$. Then $M=6$ and $\delta=d=2$.
Since $[\F_5^\times:K]=2$, we have $K=\{\pm1\}$ and
$L=\Q(\zeta_5+\zeta_5^{-1})=\Q(\sqrt{5})$.

Fix $c\in\F_{25}^\times$. The scalar orbit of $cH$
consists of $cH$ and $2cH$.
The restriction of $\chi$ to $\F_5^\times$ has kernel $K$.
Since $2\notin K$ but $2^2\in K$, we have $\chi(2)=-1$.
With $G_0=-1$, \eqref{eq:resolvent-expansion} gives
\[
\begin{aligned}
R_0(c)&=\eta(c)+\eta(2c)
       =\tfrac12\bigl(-1+\chi(c)^{-2}G_2\bigr),\\
R_1(c)&=\eta(c)-\eta(2c)
       =\tfrac12\bigl(\chi(c)^{-1}G_1+\chi(c)^{-3}G_3\bigr).
\end{aligned}
\]
By \eqref{eq:resolvent-valuation}, $v_5(R_0(c))=0$ and
$v_5(R_1(c))=1/2$. Hence $R_1(c)\ne0$, so $\eta(c)\ne\eta(2c)$.

By \eqref{eq:intro-galois-action}, the nontrivial automorphism
$\sigma_2|_L$ of $L/\Q$ interchanges the two periods.
Writing $\eta(c)=u+v\sqrt{5}$ with $u,v\in\Q$, we have
$\eta(2c)=u-v\sqrt{5}$. Hence
\[
R_0(c)=2u,\qquad R_1(c)=2v\sqrt{5}.
\]
Since both resolvents are nonzero, we have $uv\ne0$ and
\[
\Q\eta(c)+\Q\eta(2c)
=\Q R_0(c)+\Q R_1(c)
=\Q\oplus\Q\sqrt{5}=L.
\]
Thus $\eta(c)$ and $\eta(2c)$ form a normal basis of $L$
over $\Q$.
\end{example}

\appendix
\clearpage

\section{Degree drop and failure of normality for the last Gauss period}
\label{app:degree-six}

In Example~\ref{ex:six}, the last Gauss period attains the
degree bound for $r=6$. For the same extension degree,
however, Frobenius orbits of lengths $2$ and $3$ can occur
together in $H$, so the argument leading to
\eqref{eq:trace-mod-ell} need not apply.
We construct examples with $d=5$ but $\eta_e\in\Q$
by making the trace counts $N(t)$ constant on
$\F_p^\times$. For $t\ne0$, a coset $xK\in H/K$ contains
exactly one element of trace $t$ if $\Tr(x)\in tK$ and
none otherwise. Thus constancy of $N(t)$ for $t\ne0$
is precisely Gurak's criterion for complete splitting
of the last factor \cite[Corollary~1]{[Gu-CM94]}.

\begin{theorem}\label{thm:six}
There exists a set $\mathcal{P}$ of primes of positive
natural density contained in the arithmetic progression
$p\equiv581\pmod{855}$ with the following property.
For each $p\in\mathcal{P}$, put
\[
r=6,\qquad e=\frac{5(p^6-1)}{171(p-1)}.
\]
Then $e$ is a positive divisor of $p^6-1$, and
\[
d=5,\qquad \eta_e=\frac{6p-171}{5},\qquad
\Phi^{(\delta)}(T)=\left(T-\frac{6p-171}{5}\right)^5.
\]
\end{theorem}

\begin{proof}
\textit{Step 1. Reduction to trace counts.}
Let $p$ be any prime satisfying $p\equiv581\pmod{855}$.
Then $p\equiv1\pmod5$ and $p\equiv68\pmod{171}$.
Since $\ord_9(68)=6$ and $\ord_{19}(68)=3$,
we have $\ord_{171}(p)=\operatorname{lcm}(6,3)=6$.
Thus the group $\mu_{171}$ of $171$st roots of unity
is contained in $\F_{p^6}^\times$.
Moreover, $\gcd(171,p-1)=1$, so
$\mu_{171}\cap\F_p^\times=\{1\}$.

The products $kz$ with $k\in(\F_p^\times)^5$ and
$z\in\mu_{171}$ are therefore distinct and form a subgroup
of order $171\,|(\F_p^\times)^5|=171(p-1)/5$. This subgroup
has index $e$ in the cyclic group $\F_{p^6}^\times$ and
hence equals $H$. Since $kz\in\F_p^\times$ if and only
if $z=1$, we obtain
\[
K=H\cap\F_p^\times=(\F_p^\times)^5,\qquad
d=[\F_p^\times:K]=5.
\]

Thus $\mu_{171}$ is a complete set of representatives
for $H/K$. For each $z\in\mu_{171}$, as $k$ ranges
over $K$, the traces $\Tr(kz)=k\Tr(z)$ are either
all zero or run through the coset $\Tr(z)K$ exactly once.
Consequently,
\[
\begin{aligned}
N(0)&=|K|\,\#\{z\in\mu_{171}:\Tr(z)=0\},\\
N(t)&=\#\{z\in\mu_{171}:\Tr(z)\in tK\}
       \qquad(t\in\F_p^\times).
\end{aligned}
\]
Since the homomorphism $t\mapsto t^{(p-1)/5}$ on
$\F_p^\times$ has kernel $K$, it induces an isomorphism
\[
\F_p^\times/K\xrightarrow{\ \sim\ }\mu_5,\qquad
tK\longmapsto t^{(p-1)/5}.
\]
Consequently, for each $t\in\F_p^\times$,
\[
N(t)=\#\{z\in\mu_{171}:
\Tr(z)^{(p-1)/5}=t^{(p-1)/5}\}.
\]
Thus, to prove that $\eta_e\in\Q$, it suffices to show
that each fifth root of unity occurs with the same
multiplicity among the values $\Tr(z)^{(p-1)/5}$
as $z$ ranges over $\mu_{171}$.

\textit{Step 2. Computation at a single prime.}
Since $p\equiv68\pmod{171}$, the residues of
$1,p,\ldots,p^5$ modulo $171$ are $1,68,7,134,49,83$,
respectively. Thus for $z\in\mu_{171}$,
\begin{equation}\label{eq:trace-polynomial}
\Tr(z)=\sum_{i=0}^{5}z^{p^i}=P(z),\qquad
P(X)=X+X^7+X^{49}+X^{68}+X^{83}+X^{134}\in\Z[X].
\end{equation}

We now specialize to the prime
$p_0=185\,578\,331\equiv581\pmod{855}$ and set
$n=(p_0-1)/5=37\,115\,666$. The element
$\xi=5^n=158\,453\,954$ of $\F_{p_0}$ is a primitive
fifth root of unity, since $\xi^5=1$ and $\xi\ne1$.
Let $R(X)$ be the remainder of $P(X)^n$ modulo
$X^{171}-1$ in $\F_{p_0}[X]$. We compute it by binary
exponentiation, reducing exponents modulo $171$ after
each multiplication. The~Euclidean algorithm then gives
\[
\begin{aligned}
\gcd(X^{171}-1,R(X))&=X^6+X^3+1,\\
\deg\gcd(X^{171}-1,R(X)-\xi^j)&=33
\qquad(0\leq j<5).
\end{aligned}
\]
For $z\in\mu_{171}$, we have $R(z)=P(z)^n=\Tr(z)^n$.
Since $p_0\nmid171$, the polynomial $X^{171}-1$ is separable.
Thus, among the values $R(z)$ with
$z\in\mu_{171}$, zero occurs with multiplicity $6$
and each fifth root of unity with multiplicity $33$.
These multiplicities sum to $6+5\cdot33=171$.

By the product formula for the resultant, we obtain
the following identity in $\F_{p_0}[T]$:
\begin{equation}\label{eq:resultant}
\operatorname{Res}_X\!\left(X^{171}-1,T-P(X)^n\right)
=\prod_{z\in\mu_{171}}\left(T-P(z)^n\right)
=T^6(T^5-1)^{33}.
\end{equation}
For $t\in\F_{p_0}^\times$, we have $\Tr(z)\in tK$
if and only if $R(z)=t^n$.
It follows from Step~1 that
\begin{equation}\label{eq:trace-distribution}
N(0)=6\,\frac{p_0-1}{5},\qquad
N(t)=33\quad(t\in\F_{p_0}^\times).
\end{equation}

\textit{Step 3. Passage to a set of primes of positive density.}
The exponents of $P$ form a reduced residue system modulo $9$.
Hence for any primitive ninth root of unity $z$ in
characteristic zero, the six terms of $P(z)$ are precisely
the roots of $X^6+X^3+1$ and sum to zero.
Since $p_0\nmid171$, reduction at any prime above $p_0$
is injective on the $171$st roots of unity. The six
primitive ninth roots therefore account for the entire
factor $T^6$ in \eqref{eq:resultant}. For each remaining
$171$st root $z$, the value $P(z)$ is a unit at every
prime above $p_0$.

For each such $z$, choose $y_z\in\overline{\Q}$ with
$y_z^5=P(z)$ and put
\[
E=\Q(\zeta_{855})\bigl(y_z:z^{171}=1,\ P(z)\ne0\bigr),
\]
where $\zeta_{855}$ is a primitive $855$th root of unity.
Every $\Q$-embedding $\sigma:E\hookrightarrow\overline{\Q}$
sends $y_z$ to a fifth root of unity times $y_{\sigma(z)}$.
Since $E$ contains all fifth roots of unity, $E/\Q$ is
Galois. At any prime of $E$ above $p_0$, inertia fixes
$\Q(\zeta_{855})$ because $p_0\nmid855$. For each $z$ with
$P(z)\ne0$, the discriminant $5^5P(z)^4$ of $X^5-P(z)$
is a unit at this prime. The roots thus have distinct
reductions, so inertia fixes each of them. Hence $E/\Q$
is unramified at $p_0$.

Fix a prime ideal $\mathfrak P_0$ of the ring of integers
of $E$ lying above $p_0$, and let
$\tau\in\Gal(E/\Q)$ be the corresponding arithmetic
Frobenius element. For every $171$st root of unity $z$,
we have $\tau(z)=z^{p_0}=z^{68}$. Since multiplication
by $68$ permutes the exponents of $P$ modulo $171$,
we obtain $\tau(P(z))=P(z^{68})=P(z)$. For $P(z)\ne0$, put $\varepsilon_z=\tau(y_z)/y_z$.
Then $\varepsilon_z^5=\tau(P(z))/P(z)=1$.
Since $p_0\equiv1\pmod5$, $\tau$ fixes every fifth root
of unity. Hence $\varepsilon_z$ is independent of the
choice of $y_z$. Denote reduction modulo $\mathfrak P_0$ by a bar.
Each $y_z$ is a unit at $\mathfrak P_0$, so the Frobenius congruence gives
\[
\overline{\varepsilon_z}
=\frac{\overline{\tau(y_z)}}{\overline{y_z}}
=\overline{y_z}^{\,p_0-1}
=P(\bar z)^n,
\]
where $n=(p_0-1)/5$. By \eqref{eq:resultant}, each fifth
root of unity occurs $33$ times among these values.
Since $p_0\ne5$, reduction is injective on the fifth
roots of unity. We therefore obtain in characteristic zero
\begin{equation}\label{eq:lifted-resultant}
\prod_{\substack{z^{171}=1\\P(z)\ne0}}
(T-\varepsilon_z)=(T^5-1)^{33}.
\end{equation}

Let $C$ be the conjugacy class of $\tau$ in $\Gal(E/\Q)$.
By the Chebotarev density theorem
\cite[Chapter~V, Theorem~3.23 and Remark~3.26(d)]{[M-CFT20]},
the rational primes unramified in $E$ with Frobenius class
$C$ have natural density $|C|/[E:\Q]$ among the primes.
Exclude the primes dividing $855$ or any of the nonzero
integers $\Norm_{E/\Q}(P(z))$ with $z^{171}=1$.
This removes only finitely many primes, so the remaining
set $\mathcal{P}$ has the same positive density. 

Fix $p\in\mathcal{P}$.
The arithmetic Frobenius elements at the prime ideals of $E$ above $p$ run through $C$,
so we may choose such an ideal $\mathfrak P$ with
Frobenius $\tau$. Restricting $\tau$ to $\Q(\zeta_{855})$
gives $\zeta_{855}^p=\tau(\zeta_{855})=\zeta_{855}^{p_0}$,
whence $p\equiv p_0\equiv581\pmod{855}$.

We now use bars for reduction modulo $\mathfrak P$
in $\overline{\F}_p$. Since $p\nmid171$ and
$\ord_{171}(p)=6$, the $171$st roots of unity reduce
bijectively onto $\mu_{171}\subseteq\F_{p^6}^\times$.
For $z^{171}=1$ with $P(z)\ne0$, the choice of
$\mathcal{P}$ ensures that $\overline{y_z}^{\,5}=P(\bar z)\ne0$.
Thus the Frobenius congruence and \eqref{eq:trace-polynomial} give
\[
\overline{\varepsilon_z}
=\frac{\overline{\tau(y_z)}}{\overline{y_z}}
=\overline{y_z}^{\,p-1}
=P(\bar z)^{(p-1)/5}
=\Tr(\bar z)^{(p-1)/5}.
\]
Since $p\ne5$, the fifth roots of unity remain distinct
modulo $\mathfrak P$. Reducing \eqref{eq:lifted-resultant}
therefore shows that each occurs exactly $33$ times among
these values. For the six primitive ninth roots $z$,
we have $\Tr(\bar z)=P(\bar z)=0$. Hence Step~1 gives
\[
N(0)=6\,\frac{p-1}{5},\qquad
N(t)=33\quad(t\in\F_p^\times).
\]
Taking $a=1$ in \eqref{eq:trace-expansion}, we obtain
\[
\eta_e
=\left(33-6\,\frac{p-1}{5}\right)
  \sum_{t\in\F_p^\times}\zeta_p^t
=6\,\frac{p-1}{5}-33
=\frac{6p-171}{5}.
\]
Since $\eta_e\in\Q$ and $d=5$, \eqref{eq:intro-last-factor}
gives $\Phi^{(\delta)}(T)=(T-\eta_e)^5$, as claimed.
\end{proof}

When $6\mid r$, the inclusion $\F_{p^6}\subseteq\F_{p^r}$
allows us to use the same subgroup $H$ as in the proof
of Theorem~\ref{thm:six}. Although its index varies with $r$,
the corresponding last Gauss period remains unchanged
provided that $p\nmid r$.

\begin{corollary}\label{cor:multiples}
Let $r$ be a positive multiple of $6$ and let $\mathcal{P}$
be as in Theorem~\ref{thm:six}. The primes $p\in\mathcal{P}$
with $p\nmid r$ form a set of positive natural density.
For each such $p$, put
\[
e=\frac{5(p^r-1)}{171(p-1)}.
\]
Then $e$ is a positive divisor of $p^r-1$, and
\[
d=5,\qquad \eta_e=\frac{6p-171}{5},\qquad
\Phi^{(\delta)}(T)=\left(T-\frac{6p-171}{5}\right)^5.
\]
\end{corollary}

\begin{proof}
Write $r=6m$. Removing the finitely many prime divisors
of $r$ from $\mathcal{P}$ does not change its density.
Fix $p\in\mathcal P$ with $p\nmid r$.

Let $H_6$ be the
subgroup of $\F_{p^6}^\times$ constructed
in the proof of Theorem~\ref{thm:six}.
Since $|H_6|=171(p-1)/5$ and
$\F_{p^6}\subseteq\F_{p^r}$, we have $[\F_{p^r}^\times:H_6]
=\frac{5(p^r-1)}{171(p-1)}=e$. Thus $e\mid p^r-1$, and by cyclicity we have
$H=(\F_{p^r}^\times)^e=H_6$. Hence
$K=H_6\cap\F_p^\times=(\F_p^\times)^5$ and
$d=[\F_p^\times:K]=5$.
For $x\in H_6$, we have $\Tr_{\F_{p^r}/\F_{p^6}}(x)=mx$.
Since $p\nmid m$, the map $\zeta_p\mapsto\zeta_p^m$
defines an automorphism $\sigma_m$ of $\Q(\zeta_p)$.
By transitivity of the trace and Theorem~\ref{thm:six}, we obtain
\[
\begin{aligned}
\eta_e
&=\sum_{x\in H_6}\zeta_p^{m\Tr_{\F_{p^6}/\F_p}(x)}
 =\sigma_m\left(\sum_{x\in H_6}
   \zeta_p^{\Tr_{\F_{p^6}/\F_p}(x)}\right)\\
&=\sigma_m\left(\frac{6p-171}{5}\right)
 =\frac{6p-171}{5}.
\end{aligned}
\]
The last equality holds because $\sigma_m$ fixes $\Q$.
Since $d=5$, \eqref{eq:intro-last-factor} gives
\[
\Phi^{(\delta)}(T)
=(T-\eta_e)^5
=\left(T-\frac{6p-171}{5}\right)^5.\qedhere
\]
\end{proof}

We return to the case $r=6$ and the primes
$p\in\mathcal P$ of Theorem~\ref{thm:six}.
Replacing $H$ by its subgroup $\mu_{171}$ yields a last
Gauss period that attains the degree bound in
\eqref{eq:intro-degree-bound} but whose conjugates are
linearly dependent over $\Q$.

\begin{proposition}\label{prop:full-degree}
Let $r=6$ and let $\mathcal{P}$ be as in Theorem~\ref{thm:six}.
For each $p\in\mathcal{P}$, put \mbox{$e'=(p^6-1)/171$}.
Then $\Q(\eta_{e'})=\Q(\zeta_p)$, and the $p-1$ conjugates
of $\eta_{e'}$ satisfy at least four independent linear
relations over $\Q$.
\end{proposition}

\begin{proof}
The subgroup of index $e'$ in $\F_{p^6}^\times$ is
$H'=\mu_{171}$. For $a\in\F_p^\times$ and $t\in\F_p$, put
\[
\theta(a)=\sum_{z\in H'}\psi(az),\qquad
N'(t)=\#\{z\in H':\Tr(z)=t\}.
\]
By \eqref{eq:intro-galois-action},
$\theta(a)=\sigma_a(\eta_{e'})$. Since $\gcd(171,p-1)=1$,
we have $H'\cap\F_p^\times=\{1\}$, so the degree bound
in \eqref{eq:intro-degree-bound} is $p-1$.

The automorphism $z\mapsto z^{p^2}$ of $\F_{p^6}$
has order $3$ and preserves the trace.
The congruence $p\equiv68\pmod{171}$ gives
$\gcd(171,p^2-1)=3$, so its fixed points in $H'$
are precisely the cube roots of unity.
Let $\rho\in\F_{p^6}$ be a primitive cube root of unity.
As $p\equiv-1\pmod3$, we have $\rho^p=\rho^2$, whence
\[
\Tr(1)=6,\qquad
\Tr(\rho)=\Tr(\rho^2)=3(\rho+\rho^2)=-3.
\]
Every nontrivial orbit has length $3$ and contributes $3$ to a single trace
count. Since $6\ne-3$ in $\F_p$, we obtain
\[
N'(t)\equiv
\begin{cases}
1 & \text{if } t=6,\\
2 & \text{if } t=-3,\\
0 & \text{otherwise}
\end{cases}
\pmod3.
\]
Suppose that $\sigma_a$ fixes $\eta_{e'}$.
The coefficient comparison following
\eqref{eq:trace-expansion}, applied to $H'$, gives
$N'(at)=N'(t)$ for all $t\in\F_p$.
In particular, $N'(6a)=N'(6)\equiv1\pmod3$,
so $6a=6$ and hence $a=1$.
Thus $\operatorname{Stab}(\eta_{e'})=\{1\}$.
It follows that $\Q(\eta_{e'})=\Q(\zeta_p)$ and that
the $p-1$ values $\theta(a)=\sigma_a(\eta_{e'})$,
$a\in\F_p^\times$, are precisely the distinct conjugates
of $\eta_{e'}$ over $\Q$.

To obtain linear relations among these conjugates, let
$e$, $H$ and $K$ be as in the proof of Theorem~\ref{thm:six}.
By Step~1 of that proof,
\[
H=(\F_{p^6}^\times)^e=KH',\qquad
K=(\F_p^\times)^5,\qquad K\cap H'=\{1\}.
\]
Hence, for every $b\in\F_p^\times$,
\[
\begin{aligned}
\sum_{a\in bK}\theta(a)
=\sum_{k\in K}\sum_{z\in H'}\psi(bkz)
=\sum_{x\in H}\psi(bx)
=\sigma_b(\eta_e)=\eta_e,
\end{aligned}
\]
where the last equality follows from $\eta_e\in\Q$.

Let $1,b_1,\ldots,b_4$ represent the five cosets of $K$
in $\F_p^\times$. Subtracting the sum over $K$ from each
of the other four coset sums, we obtain
\[
\sum_{a\in b_jK}\theta(a)-\sum_{a\in K}\theta(a)=0,
\qquad 1\leq j\leq4.
\]
For each $1\leq j\leq4$, the coefficient of $\theta(b_j)$
is $1$ in the $j$th relation and $0$ in the other three.
Thus the four relations are linearly independent over $\Q$.
\end{proof}

Neither construction contradicts Conjecture~\ref{conj1}.
For each fixed $e$, the conjecture asserts that the degree
formula holds for all sufficiently large primes $p$,
uniformly in $r\geq1$ subject to $e\mid p^r-1$.
In Theorem~\ref{thm:six} and Corollary~\ref{cor:multiples},
we have $r\geq6$ and hence
\[
e=\frac{5(p^r-1)}{171(p-1)}
 =\frac{5}{171}\sum_{i=0}^{r-1}p^i
 \geq\frac{5p^5}{171}.
\]
Thus, for fixed $e$, this construction can yield a degree
drop only when $p\leq(171e/5)^{1/5}$, independently of $r$.
In Proposition~\ref{prop:full-degree}, the degree formula
holds even though the conjugates of $\eta_{e'}$ do not
form a normal basis of $\Q(\zeta_p)$ over $\Q$.

\section*{Declaration of AI use}

The author used ChatGPT and Codex (OpenAI) to assist
with literature searches, develop and check parts of
the proofs, verify the computations, and improve the
exposition. The author reviewed and revised the
resulting material and takes full responsibility
for the paper.

\end{document}